\documentclass[leqno]{amsart}
\usepackage[a4paper]{geometry}
\usepackage{amsmath,amsthm,graphicx,mathrsfs,amsfonts,amssymb}
\usepackage{mathtools,booktabs,longtable,float,enumitem,multirow,xcolor}
\usepackage[hidelinks]{hyperref}

\numberwithin{equation}{section}
\newtheorem{theorem}{Theorem}[section]
\newtheorem{lemma}[theorem]{Lemma}

\theoremstyle{definition}

\theoremstyle{plain}
\newtheorem{proposition}[theorem]{Proposition}

\newtheorem{remark}[theorem]{Remark}
\newtheorem{example}[theorem]{Example}

\newcommand{\R}{\mathbb R}
\newcommand{\Range}{\operatorname{Range}}
\newcommand{\Ker}{\operatorname{Ker}}
\newcommand{\dist}{\operatorname{dist}}
\newcommand{\prox}{\operatorname{prox}}
\newcommand{\argmin}{\operatorname*{arg\,min}}
\newcommand{\dom}{\operatorname{dom}}
\newcommand{\norm}[1]{\left\lVert#1\right\rVert}
\newcommand{\ip}[2]{\left\langle#1,#2\right\rangle}
\newcommand{\Le}{\Lambda_{\rm e}}
\newcommand{\Lc}{\Lambda_{\rm c}}
\newcommand{\Fe}{F_{\rm e}}
\newcommand{\Fc}{F_{\rm c}}

\newcommand{\MissingAsset}[1]{\fbox{\small\ttfamily\detokenize{#1}}}
\newcommand{\MissingTable}[2]{%
  \begin{table}[htbp]\centering
    \refstepcounter{table}\label{#2}%
    \tablename~\thetable.\quad\MissingAsset{#1}%
  \end{table}}
\makeatletter
\def\RegisterTable#1#2{%
  \IfFileExists{#1}{}{%
    \expandafter\def\csname preview@#1\endcsname{\MissingTable{#1}{#2}}}}
\RegisterTable{results/tables/power_table_EN.tex}{tab:power-contact}
\RegisterTable{results/tables/graph_table_EN.tex}{tab:graph-scaling}
\RegisterTable{results/tables/gram_table_EN.tex}{tab:gram-scaling}
\let\OriginalInput\input
\def\PreviewInput#1{%
  \ifcsname preview@#1\endcsname
    \csname preview@#1\endcsname
  \else
    \OriginalInput{#1}%
  \fi}
\AtBeginDocument{%
  \def\input{\@ifnextchar\bgroup{\PreviewInput}{\OriginalInput}}}
\makeatother
\NewCommandCopy{\OriginalGraphics}{\includegraphics}
\renewcommand{\includegraphics}[2][]{%
  \IfFileExists{#2}{\OriginalGraphics[#1]{#2}}{\MissingAsset{#2}}}

\title[Essential Multiplier Methods]{Essential Multiplier Methods for Degenerate Convex Constraint Representations}

\author{Xiliang Lu}
\thanks{Xiliang Lu, School of Mathematics and Statistics; Hubei Center for Applied Mathematics;
Hubei Key Laboratory of Computational Science, Wuhan University, Wuhan 430072, China
Email: {\tt xllv.math@whu.edu.cn} }

\author{Chenglin Su}
\thanks{Chenglin Su, School of Mathematics and Statistics, Wuhan University, Wuhan 430072, China
Email: {\tt monody@whu.edu.cn} }

\author{Zhiyu Tan $^\star$}
\thanks{Zhiyu Tan, School of Mathematical Sciences and Fujian Key Laboratory of Mathematical Modeling and High Performance Scientific Computing, Xiamen University, Fujian, 361005, China
Email: {\tt zhiyutan@xmu.edu.cn} }

\thanks{This work was supported in part by the National Key Research and Development Project of China (Grant No. 2024YFA1012503). The first author was also supported in part by the National Natural Science Foundation of China (Grant Nos. 12371424, U24A2002, 12561160122). The third author was also supported in part by the National Natural Science Foundation of China (Grant No. 12401542) and the Natural Science Foundation of Fujian Province of China (Grant No. 2026J001044).\\ \quad\ \ \  *\textit{The third author is the corresponding author.}}

\date{}

\begin{document}
\maketitle
\lefthyphenmin=2 \righthyphenmin=3

{\bf Abstract:}\hspace*{10pt} {
A convex linear-image constraint can define a well-posed primal problem
while its ambient dual is unattained or requires large multipliers.
Essential multipliers express stationarity on the reachable constraint
and lead to Uzawa and augmented Lagrangian methods on an attained
reduced dual. Under strong convexity, both the classical and essential
methods recover the primal solution, even without ambient dual
attainment. Additional smoothness makes primal and reachable-dual errors
equivalent and yields geometric convergence of the essential methods
for fixed admissible parameters. Finite-step bounds and local contact
analysis quantify representation-induced delays. In a degree-$p$
homogeneous contact model, classical primal errors decay as
$k^{-1/(2p-1)}$ for fixed admissible parameters. An artificial contact
family and two application-motivated models compare the four methods,
including projection and inner-solve costs. The essential reformulation
avoids ambient normal-extension difficulties when projection onto the
reachable constraint can be computed efficiently.

}

{{\bf Keywords:}\hspace*{10pt}  essential multipliers, constraint representation, Uzawa method,
augmented Lagrangian method, convergence rates}
\vspace{8pt}


%===============================================================================
\section{Introduction}\label{sec:introduction}
Consider the convex optimization problem
\begin{equation}\label{eq:primal}
 \min_{x\in\R^n}f(x)\qquad\text{subject to }Ax\in K,
\end{equation}
where $A:\R^n\to\R^m$ is linear and $K$ is nonempty, closed and
convex. Linear-image constraints encompass conic models, residual bounds,
network constraints and semidefinite relaxations
\cite{Rockafellar1970,RockafellarWets,BoydVandenberghe,BiswasEtAl}.
Lagrange multipliers express stationarity and duality and drive Uzawa and
augmented Lagrangian methods (ALM)
\cite{ArrowHurwiczUzawa,Hestenes1969,Powell1969,Bertsekas1982}.
This paper asks how the constraint representation affects their existence
and the convergence of these methods, even when the primal problem is
well posed.

The distinction is visible in the reachable constraint
\begin{equation}\label{eq:intro-D}
 Y=\Range A,\qquad D=K\cap Y.
\end{equation}
The constraints $Ax\in K$ and $Ax\in D$ have the same feasible set.
Classical methods nevertheless use $P_K$ and the ambient normal cone
$N_K$, so equivalent representations can have different multiplier sets
and iteration trajectories. In particular, a strongly convex,
well-conditioned primal problem may have an unattained ambient dual or
require a large multiplier extension. The central questions are therefore
separate: whether classical methods still recover the primal solution,
and how much their ambient representation slows that recovery.

Classical constraint qualifications, including Slater and Robinson
conditions, guarantee multiplier existence
\cite{Slater1950,Robinson1976,ZoweKurcyusz,BonnansShapiro}.
Constant-rank and cone-continuity conditions refine the relation between
regularity and algorithmic limits
\cite{AndreaniHaeserSchuverdtSilva,AndreaniConeContinuity,AndreaniStrictCQ}.
When exact multipliers are unavailable, approximate KKT and sequential
stationarity conditions provide convergence tools
\cite{AndreaniHaeserMartinez,AndreaniMartinezSvaiter,BorgensEtAl}.
A complementary approach is to formulate stationarity directly on the
reachable constraint, before attempting an ambient extension.

Tan introduced this approach through the essential Lagrange multiplier
in Hilbert spaces \cite{Tan2026}. In our finite-dimensional setting, an
essential multiplier is $\nu\in Y$ satisfying
\[
 -A^\top\nu\in\partial f(x^*),\qquad
 \nu\in N_D^Y(Ax^*).
\]
For a finite convex objective, the essential multiplier set at a solution
is nonempty, compact and convex; differentiability at the solution makes
it a singleton. A classical multiplier is an ambient normal whose
projection onto $Y$ is essential. Building on Tan's framework and
standard convex calculus \cite{BorweinLewis,BC2017}, we use this
set-valued formulation to distinguish reachable stationarity from the
existence and size of its ambient normal extension.
 
The algorithms are also organized according to this distinction. 
Replacing $(\R^m,K)$ by $(Y,D)$ yields essential Uzawa and essential ALM:
standard forward--backward and proximal-point iterations on an attained
reduced dual \cite{Rockafellar1976,RockafellarPPA,CombettesWajs,BC2017}.
Compared with the classical methods, for fixed $(f,A,D)$, Euclidean structure, parameters and initialization,
their convergence trajectories are independent of the remaining ambient geometry. The same comparator estimates apply to the classical dual, even when its infimum is not attained
\cite{Guler1991,GRV}. Exact classical ALM primal convergence is covered
more generally by Andrews, Carpentier and Taylor
\cite[Theorem 3.9]{ACT2026}; we give a self-contained specialization
alongside the Uzawa argument. Related inverse-problem analyses likewise
relax classical source or multiplier assumptions
\cite{FrickGrasmair,JiaoEtAl}. The attained essential dual thus supplies
both a convergent reference and a common proof route for classical primal
recovery.

Convergence alone does not quantify the cost of a constraint
representation. Normal-extension bounds and feasibility error bounds
relate this cost to constraint geometry
\cite{Hoffman1952,BauschkeBorweinLi,LewisPang}.
The uniform characterization used below is the subspace specialization
of \cite[Theorem 4.4]{NgYang2004}, with the same prescribed constant.

At tangential contact, ambient multipliers may escape to infinity
while the primal response converges slowly. The unit-step quadratic
disk trajectory coincides with the Dykstra example in
\cite[Example 5.3]{BauschkeBorwein1994}.
For the scalar inverse-power model, the matching value bounds in
\cite[Remark 2.3, Theorem 4.6 and Lemma A.1]{GRV}
determine the escape order, while the recurrence asymptotics in
\cite[Example 2.7]{BauschkeDaoNollPhan2016}
give the leading constant after a reciprocal change of variables.
We reduce the coupled Uzawa/ALM trajectories to this scalar recurrence
and track their primal responses to identify the decay order and
leading vector. A square-root estimate based on the total dual gap
can miss this rate and direction.

Related epigraph contact models have been analyzed for alternating
projections and Douglas--Rachford iterations
\cite[Examples 4.6 and 5.4]{BauschkeDaoNollPhan2016}.
For Dykstra-type projection methods, the rate theorem of Wang and Pong
\cite[Assumption 4.1 and Theorem 5.3]{WangPong2024}
assumes a relative-interior qualification, which fails in the
nonattained contact models considered here.

Our analysis follows this progression. Sections~\ref{sec:essential}--
\ref{sec:algorithms} establish essential duality, the four methods, and
primal and effective-force recovery without classical multiplier
existence; under the stated smoothness assumptions, the essential
reference converges geometrically.
Proposition~\ref{prop:primal-dual} makes the relation between
primal and reachable-dual rates explicit, without assuming ambient
attainment. Section~\ref{sec:geometry} provides
the quantitative comparison. Theorem~\ref{thm:barrier} bounds progress
from zero multipliers by the cumulative step or penalty budget.
Four examples quantify the effect of contact geometry.
Section~\ref{sec:numerics} compares the four methods on an
artificial contact family and two models motivated by applications,
using generated data.

\section{Essential multipliers and duality}
\label{sec:essential}
We first separate reachable stationarity from ambient normal extension,
then establish the dual reference used by the algorithms.
All spaces are finite-dimensional Euclidean spaces, with inner product
$\ip\cdot\cdot$ and norm $\norm\cdot$. The standing assumptions and the
additional objective assumptions used below are as follows.
\begin{enumerate}[label=(A\arabic*),start=0]
\item\label{ass:base} $A:\R^n\to\R^m$ is linear and nonzero,
$K\subset\R^m$ is nonempty, closed and convex, and
\begin{equation}\label{eq:spaces}
 Y=\Range A,\qquad D=K\cap Y,\qquad C:=\{x\in \R^n:\ Ax \in D\}\ne\varnothing.
\end{equation}
The objective $f:\R^n\to\R$ is finite and convex.
\item\label{ass:strong} There is $\mu>0$ such that
$f-\mu\norm{\cdot}^2/2$ is convex.
\item\label{ass:smooth} The objective is differentiable and
$\norm{\nabla f(x)-\nabla f(y)}\le M\norm{x-y}$ for every $x,y\in\R^n$,
with $M>0$.
\end{enumerate}
Assumption~\ref{ass:base} is used throughout.
Assumption~\ref{ass:strong} is required for the dual recovery and all
algorithmic results; Assumption~\ref{ass:smooth} is added only where stated,
in particular for the linear essential benchmark. Under
Assumptions~\ref{ass:base}--\ref{ass:strong}, coercivity and strong convexity
give a unique primal solution $x^*$. Whenever an optimizer is considered, set
$z^*=Ax^*$ and $p^*=f(x^*)$. The smallest positive singular value of $A$
is denoted by $\sigma_A^+$. For another nonzero linear map $B$,
$\sigma_B^+$ has the analogous meaning.

\subsection{Convex-analytic notation and basic facts}
For a nonempty closed convex set $S$ in its specified Euclidean space, define
\begin{align*}
 P_Sy&=\argmin_{z\in S}\norm{y-z},&
 \dist(y,S)&=\norm{y-P_Sy},\\
 \delta_S(y)&=\begin{cases}0,&y\in S,\\+\infty,&y\notin S,\end{cases}&
 \sigma_S(v)&=\sup_{z\in S}\ip v z,\\
 N_S(z)&=\{v:\ip v{y-z}\le0\text{ for every }y\in S\}\quad(z\in S).
\end{align*}
Set $N_S(z)=\varnothing$ if $z\notin S$. In particular, the ambient and
relative normals to $D$ are
\begin{equation}\label{eq:normal-definitions}
 \begin{aligned}
 N_D(z)&=\{v\in\R^m:\ip v{y-z}\le0\text{ for every }y\in D\},\\
 N_D^Y(z)&=\{\nu\in Y:\ip\nu{y-z}\le0\text{ for every }y\in D\}.
 \end{aligned}
\end{equation}
Thus $N_D(z)=N_D^Y(z)+Y^\perp$ and $P_YN_D(z)=N_D^Y(z)$.
For a proper convex function $h$, its subdifferential and conjugate are
\[
 \partial h(x)=\{q:h(y)\ge h(x)+\ip q{y-x}\text{ for every }y\},
 \qquad h^*(q)=\sup_x\{\ip qx-h(x)\}.
\]
For proper closed convex $h$ and $s>0$, write
\[
 \prox_{s h}(v)=\argmin_w\{h(w)+\norm{w-v}^2/(2s)\}.
\]
Objects marked by $Y$ are computed in $Y$ with its inherited Euclidean
structure; in particular the essential proximal maps and normals use that
space. Both $P_S$ and $\prox_{s h}$ are nonexpansive.

The following standard facts will be used with their stated spaces
\cite{Rockafellar1970,BC2017}:
\begin{align}
 h(x)+h^*(q)&\ge\ip qx,
 \quad\text{with equality iff }q\in\partial h(x),\label{eq:fenchel}\\
 \sigma_S&=\delta_S^*,\qquad
 v\in N_S(z)\ \Longleftrightarrow\ z\in\partial\sigma_S(v),
 \label{eq:support-normal}\\
 \prox_{s\sigma_S}(v)&=v-sP_S(v/s),\label{eq:moreau}\\
 \partial\dist(\cdot,S)(z)&=N_S(z)\cap\overline B\quad(z\in S),
 \label{eq:distance-subgradient}
\end{align}
where $\overline B$ is the closed unit ball in the relevant space.
A finite convex function is continuous, has locally bounded subgradients,
and satisfies the subdifferential sum rule with an indicator of a nonempty
closed convex feasible set. Hence, under Assumption~\ref{ass:base},
\begin{equation}\label{eq:primal-optimality}
 x^*\in\argmin_C f
 \quad\Longleftrightarrow\quad
 0\in\partial f(x^*)+N_C(x^*).
\end{equation}
Under Assumption~\ref{ass:strong}, $f^*$ is finite and differentiable with
$1/\mu$-Lipschitz gradient. If Assumption~\ref{ass:smooth} also holds,
$f^*$ is $1/M$-strongly convex \cite{BC2017}.

The reachable set $D$ contains all feasible images. Two ambient sets are
equivalent for a fixed $A$ if they have the same intersection with $Y$.
Following Tan \cite[Definition 1.1]{Tan2026}, define the multiplier sets
\begin{align}
 \Le(x^*)&=\{\nu\in N_D^Y(z^*):-A^\top\nu\in\partial f(x^*)\},\label{eq:Le}\\
 \Lc(x^*)&=\{\lambda\in N_K(z^*):-A^\top\lambda\in\partial f(x^*)\}.\label{eq:Lc}
\end{align}
The first consists of essential multipliers and the second of classical
ambient multipliers. Since $A^\top\lambda=A^\top P_Y\lambda$, only the
reachable component affects stationarity.

Under Assumption~\ref{ass:strong}, introduce the response and dual functions
\begin{align}
 x(v)&=\argmin_x\{f(x)+\ip v{Ax}\}=\nabla f^*(-A^\top v),
 \qquad L=\norm A^2/\mu,\label{eq:response}\\
 \Fe(\nu)&=f^*(-A^\top\nu)+\sigma_D(\nu),\quad\nu\in Y,
 \qquad
 \Fc(\lambda)=f^*(-A^\top\lambda)+\sigma_K(\lambda),\quad\lambda\in\R^m.
 \label{eq:duals}
\end{align}
Write $g(v)=f^*(-A^\top v)$; then $\nabla g(v)=-Ax(v)$ and $g$ is
$L$-smooth. Moreover
\[
 x(v)=x(P_Yv),\qquad
 \norm{x(v)-x(w)}\le(\norm A/\mu)\norm{v-w}.
\]
For $S=D$ or $K$, with $v$ in its respective space, set
\begin{equation}\label{eq:gap-definitions}
 \Phi(v)=f^*(-A^\top v)+p^*+\ip v{z^*},\qquad
 \Sigma_S(v)=\sigma_S(v)-\ip v{z^*}.
\end{equation}
The function $\Phi$ is the Fenchel gap at $x^*$, and $\Sigma_S$ is the
support gap at the feasible image $z^*$; both are nonnegative. Their sum is
\begin{equation}\label{eq:two-gaps}
 F_S(v)+p^*=\Phi(v)+\Sigma_S(v),\qquad S=D\text{ or }K.
\end{equation}

We also fix the geometric notation used in Section~\ref{sec:geometry}.
For $z\in D$ and $\nu\in N_D^Y(z)$, define
\begin{equation}\label{eq:E}
 \mathcal E_K(\nu;z)=\inf\{\norm\lambda:\lambda\in N_K(z),\ P_Y\lambda=\nu\},
 \qquad\inf\varnothing=+\infty.
\end{equation}
This is the least norm of an ambient normal extending $\nu$. A nonempty
extension set is closed and convex and has a least-norm member. At a solution,
write
\begin{equation}\label{eq:costs}
 m_{\rm e}=\min_{\nu\in\Le(x^*)}\norm\nu,\qquad
 m_{\rm c}=\inf_{\lambda\in\Lc(x^*)}\norm\lambda.
\end{equation}
The essential minimum is justified below; $m_{\rm c}=+\infty$ when
$\Lc(x^*)=\varnothing$. The global relative error-bound constant is
\begin{equation}\label{eq:kappa-definition}
 \kappa(K,Y)=\sup_{y\in Y\setminus D}
 \frac{\dist(y,D)}{\dist(y,K)}\in[0,+\infty],\qquad\sup\varnothing=0.
\end{equation}
A finite local error-bound constant at $z$ means a number $\kappa$ for which
$\dist(y,D)\le\kappa\dist(y,K)$ for every $y\in Y$ in some neighborhood
of $z$. The global and local constants are distinguished whenever used.
Finally, let $\bar x=\argmin f$, $e_0=\norm{\bar x-x^*}$ and
$d_0=\dist(A\bar x,K)$ under Assumption~\ref{ass:strong}.
For an algorithmic parameter sequence $s_j>0$, its cumulative parameter is
$W_k=\sum_{j<k}s_j$. In Uzawa $s_j=\tau_j$; in ALM $s_j=\beta_j$.

\subsection{Essential optimality and ambient extension}
\begin{proposition}[Essential optimality and ambient extension]\label{prop:optimality}
For every $x\in C$,
\begin{equation}\label{eq:pullback}
 N_C(x)=A^\top N_D^Y(Ax),\qquad
 A^\top|_Y:Y\longrightarrow\Range A^\top\text{ is an isomorphism}.
\end{equation}
If $f$ is finite and convex, $x^*$ is optimal if and only if
$\Le(x^*)\ne\varnothing$. This set is compact and convex, and is a singleton
when $f$ is differentiable at $x^*$. Moreover,
\begin{equation}\label{eq:extension-set}
 \Lc(x^*)=\{\lambda\in N_K(z^*):P_Y\lambda\in\Le(x^*)\}.
\end{equation}
\end{proposition}
For differentiable
objectives, Tan's Theorems 3.1--3.3 establish the essential existence and
uniqueness statements; the ambient extension criterion in Theorem 3.5 treats
the case of a nonzero essential multiplier
\cite[Theorems 3.1--3.3 and 3.5]{Tan2026}. The following proof also covers
finite-valued nonsmooth convex objectives, for which the essential multiplier
may be nonunique.

\begin{proof}
The normal-cone pullback rule \cite{Rockafellar1970,BC2017} applies to
$A:\R^n\to Y$: it is surjective and $D$ has nonempty relative interior
in its affine hull. This gives \eqref{eq:pullback}; the isomorphism follows
from $Y=(\Ker A^\top)^\perp$.
Since $f$ is finite, the sum rule
\cite[Theorem 23.8]{Rockafellar1970} and \eqref{eq:primal-optimality}
give essential optimality. The defining sets are closed and convex;
boundedness of $\partial f(x^*)$ and the inverse of $A^\top|_Y$ give
compactness. Differentiability fixes the force and hence the multiplier.
Finally, $D\subset K$ and $A^\top\lambda=A^\top P_Y\lambda$ give
\eqref{eq:extension-set}.
\end{proof}

Equivalent representations can already differ at the multiplier level.
For $Ax=(x,0)$ and $f(x)=(x-1)^2/2$, both $K=\{0\}$ and
$K=\{(u,r):r\ge u^2\}$ impose $x=0$, but only the first admits an
ambient multiplier. Their essential multiplier is the same. If
$K=\{b\}\subset Y$, adding a vector in $Y^\perp$ instead produces
harmless ambient nonuniqueness without changing stationarity.
For a nonsmooth objective, uniqueness need not hold:
$f(t)=|t|+t^2/2$, $C=\{0\}$ and $A=I$ give $\Le(0)=[-1,1]$.

\subsection{Dual values and primal recovery}\label{sec:duality}
Assume Assumptions~\ref{ass:base}--\ref{ass:strong}.
\begin{proposition}[Dual values and primal recovery]\label{prop:duals}
The functions $\Fe$ and $\Fc$ in \eqref{eq:duals} are proper, closed and convex and satisfy
\begin{equation}\label{eq:dual-values}
 \min_Y\Fe=\inf_{\R^m}\Fc=-p^*,\qquad
 \argmin\Fe=\Le(x^*),\quad \argmin\Fc=\Lc(x^*).
\end{equation}
For either $F_S=f^*(-A^\top\cdot)+\sigma_S$, $S=D$ or $K$, on its
respective space,
\begin{equation}\label{eq:recovery}
  \frac\mu2\norm{x(v)-x^*}^2\le\Phi(v)\le F_S(v)+p^*.
 \end{equation}
\end{proposition}

\begin{proof}
Fenchel equality and \eqref{eq:support-normal} identify zero dual gap
with the respective multiplier conditions; Proposition~\ref{prop:optimality}
gives essential attainment. For ambient equality, the proper convex value
function $q(b)=\inf\{f(x):Ax-b\in K\}$ is lower semicontinuous:
along a convergent perturbation sequence with bounded values, approximate
minimizers have a subsequence in a compact sublevel of the coercive $f$.
As $q^*(w)=f^*(A^\top w)+\sigma_K(-w)$, biconjugacy
\cite{Rockafellar1970} gives $p^*=q(0)=-\inf\Fc$.
Both duals are closed, convex and finite at zero. Finally, strong convexity
of $f+\ip v{A\cdot}$ gives the first inequality in \eqref{eq:recovery};
the second is \eqref{eq:two-gaps}.
\end{proof}

The proposition supplies the attained dual reference used throughout the
comparison of ambient representations.

\begin{proposition}[Primal and reachable-dual errors]\label{prop:primal-dual}
Under Assumptions~\ref{ass:base}--\ref{ass:strong}, for every
$v\in\R^m$,
\begin{equation}\label{eq:primal-dual-one-sided}
 \norm{x(v)-x^*}\le\frac{\norm A}{\mu}
       \dist(P_Yv,\Le(x^*)).
\end{equation}
If Assumption~\ref{ass:smooth} also holds, then $\Le(x^*)=\{\nu^*\}$ and
\begin{align}
 \frac{\sigma_A^+}{M}\norm{P_Yv-\nu^*}
 &\le\norm{x(v)-x^*}
 \le\frac{\norm A}{\mu}\norm{P_Yv-\nu^*},\label{eq:primal-dual-equivalence}\\
 \frac\mu2\norm{x(v)-x^*}^2
 &\le\Phi(v)\le\frac M2\norm{x(v)-x^*}^2.\label{eq:fenchel-error}
\end{align}
Thus, along any multiplier sequence, the primal error and the
reachable-dual error have the same algebraic orders and the same
asymptotic root factor. In particular, one is R-linearly convergent if
and only if the other is. No ambient multiplier is required.
\end{proposition}
These estimates follow from standard strong-monotonicity and
smoothness inequalities \cite{BC2017}; we record their application to
the reachable component to distinguish primal error from total dual gap.

\begin{proof}
Since $x(\nu)=x^*$ for $\nu\in\Le(x^*)$, the response Lipschitz estimate
in \eqref{eq:response} gives \eqref{eq:primal-dual-one-sided}.
Under smoothness, stationarity gives the reverse bound:
\[
 \sigma_A^+\norm{P_Yv-\nu^*}
 \le\norm{A^\top(v-\nu^*)}
 =\norm{\nabla f(x(v))-\nabla f(x^*)}
 \le M\norm{x(v)-x^*}.
\]
Moreover, Fenchel equality writes $\Phi(v)$ as
$f(x^*)-f(x(v))-\ip{\nabla f(x(v))}{x^*-x(v)}$.
Strong convexity and the descent lemma \cite{BC2017} give
\eqref{eq:fenchel-error}. Two-sided bounds by fixed positive constants
preserve algebraic orders, asymptotic root factors and R-linear convergence.
\end{proof}

\section{Uzawa and augmented Lagrangian methods}\label{sec:algorithms}
The attained essential dual now turns the multiplier distinction into
two algorithmic formulations. We first present the four updates together,
then establish essential convergence and classical primal recovery.
Assumptions~\ref{ass:base}--\ref{ass:strong} apply throughout this section.
The response, dual functions and constant $L$ are defined in
Section~\ref{sec:essential}.

\subsection{Four algorithms in a common format}
Table~\ref{tab:four-algorithms} presents the classical and essential methods
side by side. Uzawa allows a variable step sequence $0<\tau_k\le1/L$;
ALM allows any $\beta_k>0$. Convergence results below additionally
require $W_k\to\infty$. A prescribed finite number $N$ of updates specifies
the output; a practical stopping test can be applied to the same iterates.
Constant parameter sequences in the explicit rate calculations below are
special cases of this format. Bold symbols identify the different
constraint set, multiplier and space.
The convergence statements in this section concern the
exact projections and subproblem solutions specified in the table.

\begin{table}[htbp]
\caption{Classical and essential algorithms. }
\label{tab:four-algorithms}
\centering
\setlength{\tabcolsep}{5pt}
\begin{tabular}{@{}p{.48\linewidth}p{.48\linewidth}@{}}
\toprule
\textbf{Classical Uzawa} & \textbf{Essential Uzawa}\\
\begin{minipage}[t]{\linewidth}\small
\textbf{Input:} $f,A,\boldsymbol K$, $\boldsymbol\lambda^0\in\boldsymbol{\R^m}$,
$\{\tau_k\}$, $N$.\\
\textbf{For} $k=0,\ldots,N-1$:
\begin{equation}\label{eq:classical-U}
\begin{aligned}
 x_{\rm c}^k&=x(\boldsymbol\lambda^k),\\
 d_{\rm c}^k&=P_{\boldsymbol K}(Ax_{\rm c}^k+\boldsymbol\lambda^k/\tau_k),\\
 \boldsymbol\lambda^{k+1}&=\boldsymbol\lambda^k+
 \tau_k(Ax_{\rm c}^k-d_{\rm c}^k).
\end{aligned}
\end{equation}
\textbf{Output:} $\boldsymbol\lambda^N$, $x_{\rm c}^N=x(\boldsymbol\lambda^N)$.
\end{minipage}
&
\begin{minipage}[t]{\linewidth}\small
\textbf{Input:} $f,A,\boldsymbol D$, $\boldsymbol\nu^0\in\boldsymbol Y$,
$\{\tau_k\}$, $N$.\\
\textbf{For} $k=0,\ldots,N-1$:
\begin{equation}\label{eq:U}
\begin{aligned}
 x_{\rm e}^k&=x(\boldsymbol\nu^k),\\
 d_{\rm e}^k&=P_{\boldsymbol D}(Ax_{\rm e}^k+\boldsymbol\nu^k/\tau_k),\\
 \boldsymbol\nu^{k+1}&=\boldsymbol\nu^k+
 \tau_k(Ax_{\rm e}^k-d_{\rm e}^k).
\end{aligned}
\end{equation}
\textbf{Output:} $\boldsymbol\nu^N$, $x_{\rm e}^N=x(\boldsymbol\nu^N)$.
\end{minipage}\\[8pt]
\midrule
\textbf{Classical ALM} & \textbf{Essential ALM}\\
\begin{minipage}[t]{\linewidth}\small
\textbf{Input:} $f,A,\boldsymbol K$, $\boldsymbol\lambda^0\in\boldsymbol{\R^m}$,
$\{\beta_k\}$, $N\ge1$.\\
\textbf{For} $k=0,\ldots,N-1$:
\begin{equation}\label{eq:classical-A1}
\begin{aligned}
 x_{\rm c}^{k+1}=\argmin_x\bigl\{f(x)\\
 {}+\tfrac{\beta_k}{2}\dist^2(Ax+\boldsymbol\lambda^k/\beta_k,\boldsymbol K)\bigr\}.
\end{aligned}
\end{equation}
\begin{equation}\label{eq:classical-A2}
\begin{aligned}
 d_{\rm c}^{k+1}&=P_{\boldsymbol K}(Ax_{\rm c}^{k+1}+\boldsymbol\lambda^k/\beta_k),\\
 \boldsymbol\lambda^{k+1}&=\boldsymbol\lambda^k+
 \beta_k(Ax_{\rm c}^{k+1}-d_{\rm c}^{k+1}).
\end{aligned}
\end{equation}
\textbf{Output:} $\boldsymbol\lambda^N$, $x_{\rm c}^N$.
\end{minipage}
&
\begin{minipage}[t]{\linewidth}\small
\textbf{Input:} $f,A,\boldsymbol D$, $\boldsymbol\nu^0\in\boldsymbol Y$,
$\{\beta_k\}$, $N\ge1$.\\
\textbf{For} $k=0,\ldots,N-1$:
\begin{equation}\label{eq:A1}
\begin{aligned}
 x_{\rm e}^{k+1}=\argmin_x\bigl\{f(x)\\
 {}+\tfrac{\beta_k}{2}\dist^2(Ax+\boldsymbol\nu^k/\beta_k,\boldsymbol D)\bigr\}.
\end{aligned}
\end{equation}
\begin{equation}\label{eq:A2}
\begin{aligned}
 d_{\rm e}^{k+1}&=P_{\boldsymbol D}(Ax_{\rm e}^{k+1}+\boldsymbol\nu^k/\beta_k),\\
 \boldsymbol\nu^{k+1}&=\boldsymbol\nu^k+
 \beta_k(Ax_{\rm e}^{k+1}-d_{\rm e}^{k+1}).
\end{aligned}
\end{equation}
\textbf{Output:} $\boldsymbol\nu^N$, $x_{\rm e}^N$.
\end{minipage}\\
\bottomrule
\end{tabular}
\end{table}

The methods differ in the set used by the projection or distance term and
in the multiplier space. Both use the same response $x(v)$, which depends
only on $P_Yv$. Essential updates remain in $Y$ because their residuals lie
in $Y$. Merely replacing a stored classical multiplier by its projection
onto $Y$ while keeping $P_K$ does not implement the essential method.
By \eqref{eq:moreau}, both Uzawa methods are forward--backward iterations:
$\lambda^{k+1}=\prox_{\tau_k\sigma_K}(\lambda^k+\tau_kAx(\lambda^k))$
and $\nu^{k+1}=\prox_{\tau_k\sigma_D}(\nu^k+\tau_kAx(\nu^k))$
\cite{CombettesWajs,BC2017}.

Strong convexity makes each ALM subproblem well posed. Its optimality
and projection conditions give $x_{\rm c}^{k+1}=x(\lambda^{k+1})$ and
$x_{\rm e}^{k+1}=x(\nu^{k+1})$, and yield the dual proximal-point identities
\begin{equation}\label{eq:resolvent}
 \lambda^{k+1}=\prox_{\beta_k\Fc}(\lambda^k),\qquad
 \nu^{k+1}=\prox_{\beta_k\Fe}(\nu^k).
\end{equation}
This is the classical ALM--proximal-point equivalence
\cite{Rockafellar1976,RockafellarPPA} on the two respective spaces.
For either method we use the response notation $x^k=x(v^k)$; for ALM and
$k\ge1$, it is precisely the preceding subproblem output.

\begin{remark}[Uzawa step size]\label{rem:steps}
We use $0<\tau_k\le1/L$ for the common estimates, including the unattained ambient dual. For an attained dual, forward--backward convergence also holds when $0<\inf_k\tau_k\le\sup_k\tau_k<2/L$ \cite{CombettesWajs,BC2017}.
\end{remark}

\subsection{Essential convergence and rates}
A single comparator inequality underlies both methods. Using an essential
minimizer as the comparator gives convergence and finite-constant rates;
Section~\ref{sec:classical} uses the same estimate without attainment.
The following estimates and the essential benchmark for the two
dual formulations are
applications of proximal descent and contraction theory
\cite{CombettesWajs,BC2017,Guler1991}.

\begin{lemma}[Comparator inequalities]\label{lem:compare}
Let $F=g+h$, where $g$ is convex and $L$-smooth and $h$ is proper,
closed and convex. For $\tau>0$,
$z^+=\prox_{\tau h}(z-\tau\nabla g(z))$ and any $u\in\dom F$,
\begin{equation}\label{eq:FB}
 2\tau[F(z^+)-F(u)]\le\norm{z-u}^2-\norm{z^+-u}^2
                  -(1-\tau L)\norm{z^+-z}^2.
\end{equation}
For $\beta>0$ and $z^+=\prox_{\beta F}(z)$,
\begin{equation}\label{eq:PP}
 2\beta[F(z^+)-F(u)]\le\norm{z-u}^2-\norm{z^+-u}^2-\norm{z^+-z}^2.
\end{equation}
Neither inequality assumes attainment of the minimum.
\end{lemma}

Equation~\eqref{eq:FB} is \cite[Lemma A.9(i)]{GRV}, with the smooth
and nonsmooth terms interchanged in notation. Taking the smooth term
to be zero gives \eqref{eq:PP} (its Lipschitz constant can tend to zero).
The estimate is pointwise in the step size and therefore applies to the
variable parameters used below.

\begin{theorem}[The essential benchmark]\label{thm:benchmark}
Under Assumptions~\ref{ass:base}--\ref{ass:strong}, use variable-step essential Uzawa
with $0<\tau_j\le1/L$ and $W_k=\sum_{j<k}\tau_j$, or essential ALM
with $\beta_j>0$ and $W_k=\sum_{j<k}\beta_j$. In either case assume $W_k\to\infty$.
The multiplier sequence converges to an element of $\Le(x^*)$, and for
any $u\in\Le(x^*)$ and $k\ge1$,
\begin{equation}\label{eq:essential-rate}
 \Fe(\nu^k)+p^*\le\frac{\norm{\nu^0-u}^2}{2W_k},\qquad
 \norm{x(\nu^k)-x^*}\le\frac{\norm{\nu^0-u}}{\sqrt{\mu W_k}}.
\end{equation}
If Assumption~\ref{ass:smooth} also holds, set $m=(\sigma_A^+)^2/M$.
Then $\Le(x^*)=\{\nu^*\}$, and for each update
\begin{equation}\label{eq:linear}
 \norm{\nu^{k+1}-\nu^*}\le q_k\norm{\nu^k-\nu^*},\qquad
 q_k=
 \begin{cases}
 q_{{\rm U},k}=\sqrt{1-2\tau_k mL/(m+L)},&\text{Uzawa},\\
 q_{{\rm A},k}=(1+\beta_k m)^{-1},&\text{ALM}.
 \end{cases}
\end{equation}
Both factors lie in $[0,1)$.
The primal error satisfies
\begin{equation}\label{eq:essential-primal-product}
 \norm{x(\nu^k)-x^*}\le\frac{\norm A}{\mu}
       \left(\prod_{j<k}q_j\right)\norm{\nu^0-\nu^*}.
\end{equation}
For a fixed parameter, $q_j=q<1$, this gives R-linear primal convergence
with root factor at most $q$.
\end{theorem}

\begin{proof}
Let \(e_k=\Fe(\nu^k)+p^*\), and put
\(s_j=\tau_j\) for Uzawa and \(s_j=\beta_j\) for ALM. Lemma
\ref{lem:compare} gives, for every \(u\in \Le(x^*)\), 
\[
 2s_j e_{j+1}
 \le \|\nu^j-u\|^2-\|\nu^{j+1}-u\|^2.
\]
It also shows that \((e_k)\) decreases. Hence
\[
 2W_ke_k\le2\sum_{j<k}s_je_{j+1}\le\|\nu^0-u\|^2,
\]
which proves the first estimate in \eqref{eq:essential-rate}.
The preceding one-step inequality also gives Fej\'er monotonicity with
respect to \(\Le(x^*)\). Since \(W_k\to\infty\), \(e_k\to0\); lower
semicontinuity identifies every cluster point with an element of \(S\),
and Fej\'er monotonicity gives convergence of the whole sequence.
Equation \eqref{eq:recovery} then proves the primal estimate.

Under smoothness, conjugacy and the singular-value bounds make $g|_Y$
$m$-strongly convex and $L$-smooth, with $m=(\sigma_A^+)^2/M$.
The standard strongly convex gradient-step estimate and resolvent
contraction \cite{BC2017} give the factors in \eqref{eq:linear}:
for Uzawa use $\tau_k\le1/L\le2/(m+L)$ and nonexpansiveness of
$\prox_{\tau_k\sigma_D}$; for ALM use $m$-strong monotonicity of
$\partial\Fe$. Iteration and \eqref{eq:primal-dual-one-sided}
give \eqref{eq:essential-primal-product}.
\end{proof}

\begin{remark}[Representation invariance]\label{prop:invariance}
Fix $f,A,D$ and the essential initialization. Table~\ref{tab:four-algorithms}
uses no information about the ambient set beyond $D$; hence equivalent
representations give identical essential multiplier and primal sequences
with the same parameters. The same conclusion holds for an identical
deterministic parameter rule based only on the essential history.
Section~\ref{sec:numerics} examines the cost of evaluating $P_D$.
\end{remark}

\subsection{Classical primal convergence without multipliers}
\label{sec:classical}
The same comparator argument applies to the classical algorithms
\eqref{eq:classical-U}--\eqref{eq:classical-A2}. Their dual $\Fc$ has
infimum $-p^*$, but may have no minimizing multiplier. A finite
approximate comparator still proves primal convergence; the reachable
component then identifies what remains bounded during ambient escape.

\begin{theorem}[Primal convergence without ambient attainment]\label{thm:ambient}
Under Assumptions~\ref{ass:base}--\ref{ass:strong}, let
$W_k=\sum_{j<k}\tau_j\to\infty$ for classical Uzawa with
$0<\tau_j\le1/L$, or $W_k=\sum_{j<k}\beta_j\to\infty$ for classical
ALM with $\beta_j>0$. For every $u\in\dom\Fc$ and $k\ge1$,
\begin{equation}\label{eq:comparator}
 0\le\Fc(\lambda^k)+p^*\le\Fc(u)+p^*+
        \frac{\norm{\lambda^0-u}^2}{2W_k}.
\end{equation}
Consequently $\Fc(\lambda^k)\to-p^*$ and $x(\lambda^k)\to x^*$.
If $\Lc(x^*)=\varnothing$, then $\norm{\lambda^k}\to\infty$.
\end{theorem}

\begin{proof}
Put \(s_j=\tau_j\) for Uzawa and \(s_j=\beta_j\) for ALM. Lemma
\ref{lem:compare}, with its last nonpositive term omitted, gives
\[
 2s_j\bigl[\Fc(\lambda^{j+1})-\Fc(u)\bigr]
 \le \|\lambda^j-u\|^2-\|\lambda^{j+1}-u\|^2
 \qquad (u\in\dom\Fc).
\]
The same lemma with \(u=\lambda^j\) shows that
\(\Fc(\lambda^j)\) decreases. Hence, summing and using
\(W_k=\sum_{j<k}s_j\),
\[
 2W_k\bigl[\Fc(\lambda^k)-\Fc(u)\bigr]
 \le \|\lambda^0-u\|^2.
\]
Since \(\inf\Fc=-p^*\), this proves \eqref{eq:comparator}.

For each $\epsilon>0$, fix a finite comparator with
$\Fc(u)+p^*<\epsilon$, available by \eqref{eq:dual-values}.
First send $k\to\infty$ at this fixed $u$ and then send $\epsilon\downarrow0$.
Equation~\eqref{eq:recovery} gives primal convergence. A bounded multiplier
subsequence would yield a minimizing cluster point by lower semicontinuity,
contradicting nonattainment.
\end{proof}

The convergence assertion is an application of nonattained
proximal-point and forward--backward theory
\cite{Guler1991,GRV}. For ALM, it is directly covered by
\cite[Theorem 3.9]{ACT2026}: strong convexity gives level-boundedness
under perturbations, and exact solves reduce that paper's
Assumption 1.2 to positive penalties with divergent sum.
The short proof above supplies the common comparator estimate used
in the representation comparison.

The approximate comparator depends on the requested dual accuracy.
When $\Lc(x^*)$ is empty, quantitative rates require additional
information about the ambient geometry.

\begin{proposition}[Recovery of the essential force]\label{prop:force}
Under Assumptions~\ref{ass:base}--\ref{ass:strong}, let $(\lambda^k)$ be
any sequence with $\Fc(\lambda^k)\to-p^*$. Then
$\nu^k=P_Y\lambda^k$ is bounded and
\begin{equation}\label{eq:force-recovery}
 \dist(\nu^k,\Le(x^*))\to0.
\end{equation}
If $f$ is differentiable, $\nu^k\to\nu^*$ and
$A^\top\lambda^k\to-\nabla f(x^*)$. If the ambient dual is unattained,
$\norm{P_{Y^\perp}\lambda^k}\to\infty$.
\end{proposition}

\begin{proof}
By \eqref{eq:recovery}, $x(\lambda^k)\to x^*$.
Local boundedness of $\partial f$ bounds
$-A^\top\lambda^k\in\partial f(x(\lambda^k))$, hence $\nu^k$ by
\eqref{eq:pullback}. Since
$-p^*\le\Fe(\nu^k)\le\Fc(\lambda^k)\to-p^*$,
lower semicontinuity identifies every cluster point with an element of
$\Le(x^*)$. This proves \eqref{eq:force-recovery} and the singleton case.
Without ambient attainment, no bounded ambient subsequence is possible;
boundedness of $\nu^k$ then forces $\norm{P_{Y^\perp}\lambda^k}\to\infty$.
\end{proof}

Tan \cite[Theorem 3.7]{Tan2026} proves the corresponding classical ALM
force recovery in a Hilbert-space setting for a smooth objective.
The finite-dimensional statement above adds nonsmooth set-valued recovery
for any ambient minimizing sequence; Theorem~\ref{thm:ambient} makes both
classical algorithms instances.Under Assumption~\ref{ass:smooth},
\eqref{eq:primal-dual-equivalence} also identifies the rates of
$x(\lambda^k)-x^*$ and $P_Y\lambda^k-\nu^*$, even if the full
multiplier diverges.

\section{How representation affects convergence}\label{sec:geometry}
Classical primal convergence survives ambient nonattainment, but its
speed need not match the essential benchmark (see Theorem \ref{thm:benchmark}). We quantify this difference
at three levels: the norm needed to extend a normal, progress within a
finite parameter budget, and the actual asymptotic response at tangency.

\subsection{Normal extension and relative error bounds}
The extension norm $\mathcal E_K$ and the global and local error-bound
constants were defined in Section~\ref{sec:essential}. We first characterize
the extension of one specified relative normal, then consider all normals.
\begin{proposition}[Directional extension cost]\label{prop:directional}
For $M\ge0$, $\mathcal E_K(\nu;z)\le M$ if and only if
\begin{equation}\label{eq:directional}
 \ip\nu{y-z}\le M\dist(y,K)\qquad\text{for every }y\in Y.
\end{equation}
It suffices that this inequality hold in a relative neighborhood of $z$.
Thus the least constant in \eqref{eq:directional} is exactly
$\mathcal E_K(\nu;z)$.
\end{proposition}
This is a specialization of the subdifferential formula for convex distance
and the sum rule \cite{Rockafellar1970,BC2017}.

\begin{proof}
An extension of norm at most $M$ gives
$\ip\nu{y-z}\le\ip\lambda{y-P_Ky}\le M\dist(y,K)$.
Conversely, the stated inequality makes $z$ a local, hence global,
minimizer of $M\dist(\cdot,K)-\ip\nu{\cdot-z}$ on $Y$.
Continuity of the distance, the sum rule and
\eqref{eq:distance-subgradient} give
\[
 0\in M(N_K(z)\cap\overline B) -\nu+Y^\perp.
\]
This supplies an extension of norm at most $M$; when $M=0$ it gives
$\nu=0$ and the zero extension.
\end{proof}

\begin{proposition}[Ng--Yang subspace characterization]\label{prop:uniform}
For $\kappa\ge0$ the following are equivalent:
\begin{align}
 &\dist(y,D)\le\kappa\dist(y,K)\quad\text{for every }y\in Y;\label{eq:EB}\\
 &\mathcal E_K(\nu;z)\le\kappa\norm\nu
   \quad\text{for every }z\in D,\ \nu\in N_D^Y(z).\label{eq:UN}
\end{align}
The best constants agree. If \eqref{eq:EB} holds only near a fixed $z\in D$,
then \eqref{eq:UN} still holds for every normal at that $z$.
\end{proposition}

Proposition~\ref{prop:uniform} is the Euclidean subspace specialization
of \cite[Theorem 4.4]{NgYang2004}, with $W=Y$ and $C_2=K$;
restriction of a functional corresponds to $P_Y$.
For $\kappa=0$ both assertions reduce to $D=Y$.
The local assertion follows from Proposition~\ref{prop:directional},
since normality gives
$\ip\nu{y-z}\le\norm\nu\dist(y,D)$ for $y\in Y$.
By Proposition~\ref{prop:optimality}, the multiplier costs satisfy
\begin{equation}\label{eq:cost-link}
 m_{\rm c}=\inf_{\nu\in\Le(x^*)}\mathcal E_K(\nu;z^*),
 \qquad m_{\rm e}\le m_{\rm c}.
\end{equation}
Thus $m_{\rm c}$ is the least ambient extension cost among essential
multipliers. It is finite and attained when ambient multipliers exist,
and equals $+\infty$ otherwise. Across equivalent representations,
finite extension costs can nevertheless become arbitrarily large.
If a local error bound with constant $\kappa$ holds at $z^*$,
Proposition~\ref{prop:uniform} gives
\[
 m_{\rm c}\le\kappa m_{\rm e}<\infty.
\]
The global constant $\kappa(K,Y)$ may be used when finite. Its being
infinite does not exclude a finite extension of a particular essential
multiplier at $z^*$.

\begin{proposition}[Geometry in standard guarantees]\label{prop:rates}
Start both methods at zero with a common admissible parameter sequence
(variable steps satisfying $0<\tau_j\le1/L$ for Uzawa).
With the respective cumulative parameter $W_k$,
\begin{align}
 \Fe(\nu^k)+p^*&\le m_{\rm e}^2/(2W_k),&
 \norm{x(\nu^k)-x^*}&\le m_{\rm e}/\sqrt{\mu W_k},\label{eq:cost-rate-e}\\
 \Fc(\lambda^k)+p^*&\le m_{\rm c}^2/(2W_k),&
 \norm{x(\lambda^k)-x^*}&\le m_{\rm c}/\sqrt{\mu W_k},\label{eq:cost-rate-c}
\end{align}
The classical estimates require $m_{\rm c}<\infty$. A local error
bound at $z^*$ allows $m_{\rm c}$ to be replaced by $\kappa m_{\rm e}$.
\end{proposition}
\begin{proof}
Choose a least-norm minimizing comparator in Theorem~\ref{thm:benchmark}
and Theorem~\ref{thm:ambient}; use \eqref{eq:recovery} and \eqref{eq:cost-link}.
\end{proof}
These estimates identify the geometric constants in standard guarantees. The
next result shows directly how an ambient representation can delay the iterates.

\subsection{A finite-step barrier for classical methods}
\label{sec:barrier}
The ambient residual at the unconstrained minimizer controls how far
classical multiplier updates can move within a cumulative parameter
budget. Recall $\bar x=x(0)$, $e_0=\norm{\bar x-x^*}$ and
$d_0=\dist(A\bar x,K)$ from Section~\ref{sec:essential}.

\begin{theorem}[Finite-step barrier]\label{thm:barrier}
Under Assumptions~\ref{ass:base}--\ref{ass:strong}, initialize the exact
classical Uzawa or ALM updates at $\lambda^0=0$.
For Uzawa, let $0<\tau_j\le1/L$ and $W_k=\sum_{j<k}\tau_j$;
for ALM, let $\beta_j>0$ and $W_k=\sum_{j<k}\beta_j$.
The parameters may depend on the preceding iterates.
For every $k\ge0$,
\begin{equation}\label{eq:barrier}
 \norm{\lambda^k}\le d_0W_k,\qquad
 \norm{x(\lambda^k)-x^*}
 \ge\left(e_0-\frac{\norm A}{\mu}d_0W_k\right)_+,
\end{equation}
where $(a)_+=\max\{a,0\}$.
\end{theorem}
This budget bound follows from nonexpansiveness of the
forward--backward map and the resolvent \cite{BC2017}; the proof identifies
the displacement constant as the initial ambient residual $d_0$.

\begin{proof}
The sum rule and $\partial\sigma_K(0)=K$ give
$\partial\Fc(0)=K-A\bar x$, hence
$\dist(0,\partial\Fc(0))=d_0$.
For either dual update $T_s$, the right-hand displacement estimate in
\cite[Lemma A.9(ii)]{GRV} gives $\norm{T_s(0)}\le sd_0$;
ALM is its zero-smooth-term case. Nonexpansiveness under the stated
parameters therefore gives
\[
 \norm{\lambda^{k+1}}\le\norm{\lambda^k}+s_kd_0,
 \qquad \norm{\lambda^k}\le d_0W_k.
\]
Finally, the response Lipschitz estimate gives
$\norm{x(\lambda^k)-\bar x}\le(\norm A/\mu)d_0W_k$;
the reverse triangle inequality proves \eqref{eq:barrier}.
\end{proof}

For $d_0>0$ and $0<\epsilon<e_0$, reaching
$\norm{x(\lambda^k)-x^*}\le\epsilon$ requires
\[
 W_k\ge\frac{\mu(e_0-\epsilon)}{\norm A\,d_0}.
\]
If $s_j\le\bar s$, with $s_j=\tau_j$ for Uzawa and $s_j=\beta_j$
for ALM, then $W_k\le k\bar s$ and necessarily
\[
 k\ge\left\lceil
 \frac{\mu(e_0-\epsilon)}{\norm A\,d_0\,\bar s}
 \right\rceil.
\]
The result applies with or without ambient multiplier attainment.
It bounds the cumulative budget; an iteration bound additionally
requires a uniform parameter bound.

\subsection{Four examples}\label{sec:examples}
In this subsection we provide four examples to keep the primal problem simple and isolate the ambient
representation. They explain delay, poor finite factors, and nonattainment.

\begin{example}[Small residual, long initial delay]\label{cor:fixed}
Let $g\in\R^d$ satisfy $\norm g=1$, and consider
\begin{equation}\label{eq:family}
 f(x)=\tfrac12\norm{x-g}^2,\ Ax=(x,0),\ 
 K_c=\{(u,r)\in\R^d\times\R:r\ge c\norm u^2\},\ c>0.
\end{equation}
Since $Y=\R^d\times\{0\}$, the condition $(x,0)\in K_c$ forces
$x=0$. Every $c>0$ therefore gives the same reachable feasible set
$D=\{(0,0)\}$ and optimizer $x^*=0$.
The unconstrained minimizer is $\bar x=g$, so $e_0=1$; however,
$(g,c)\in K_c$ gives
\[
 d_0=\dist((g,0),K_c)\le c,\qquad \dist((g,0),D)=1.
\]
Thus the ambient residual tends to zero as $c\downarrow0$ while the
initial primal error remains one.

From zero multipliers, Theorem~\ref{thm:barrier} and
$\mu=\norm A=L=1$ give $\norm{x(\lambda^k)}\ge(1-cW_k)_+$.
For $0<\epsilon<1$, define
\[
 N_{\rm c}(\epsilon;c)
 =\inf\{k\in\mathbb N_0:\norm{x(\lambda^k)}\le\epsilon\},
 \qquad\inf\varnothing=+\infty.
\]
Reaching this accuracy requires $W_k\ge(1-\epsilon)/c$.
If the classical parameters satisfy $s_j\le\bar s$ uniformly in $c$,
with $s_j=\tau_j$ for Uzawa and $s_j=\beta_j$ for ALM, then
\begin{equation}\label{eq:delay}
 N_{\rm c}(\epsilon;c)
 \ge\left\lceil\frac{1-\epsilon}{c\bar s}\right\rceil.
\end{equation}

The essential trajectories depend only on $D$ and the chosen parameters.
Identifying $Y$ with $\R^d$, their response is $x(\nu)=g-\nu$.
Essential Uzawa with $\tau=1$ gives $\nu^1=g$ and $x_{\rm e}^1=0$.
For essential ALM, subproblem optimality and the multiplier update give
\[
 x_{\rm e}^{j+1}=\frac{g-\nu^j}{1+\beta_j},\qquad
 \nu^{j+1}=\nu^j+\beta_jx_{\rm e}^{j+1},
\]
and hence
\begin{equation}\label{eq:essential-example}
 x_{\rm e}^k=\prod_{j<k}(1+\beta_j)^{-1}g.
\end{equation}
A fixed penalty $\beta>0$ gives geometric convergence with factor
$(1+\beta)^{-1}$, independent of $c$.
Under uniformly bounded classical parameters, the delay bound diverges
as $c\downarrow0$ while the essential trajectories remain unchanged.
Growing ALM penalties allow a larger cumulative budget per update.
\end{example}

\begin{example}[Multiplier attainment and slow geometric convergence]\label{sec:wedge}
Let $f(x)=5x^2-x$, $Ax=(x,0)$ and
\begin{equation}\label{eq:wedge}
 K_\theta=\{(u,r):r\ge\theta u,\ r\ge-u\},\quad
 \varepsilon=\frac{\theta^2}{1+\theta^2},\quad0<\theta\le1 .
\end{equation}
Here $D=\{0\}$; the essential and least ambient multiplier norms are
$1$ and $\varepsilon^{-1/2}$. From zero multipliers,
\begin{align}
 x_{\rm c}^k&=\tfrac1{10}\prod_{j<k}(1-\tau_j\varepsilon/10),&
 x_{\rm e}^k&=\tfrac1{10}\prod_{j<k}(1-\tau_j/10),\label{eq:wedge-U}\\
 x_{\rm c}^k&=\tfrac1{10}\prod_{j<k}\frac{10}{10+\beta_j\varepsilon},&
 x_{\rm e}^k&=\tfrac1{10}\prod_{j<k}\frac{10}{10+\beta_j}.
 \label{eq:wedge-A}
\end{align}
For Uzawa with $0<\tau_j\le10$, and for ALM with $\beta_j>0$,
the trajectory stays in the ray $\lambda=l(\theta,-1)$, $l\ge0$. Projection gives
$u=x/(1+\theta^2)$, so its horizontal force updates by
$a^+=a+s\varepsilon x$. Substitution of $x=(1-a)/10$ for Uzawa
or $x=(1-a^+)/10$ for ALM proves the formulas.
The least normal with horizontal component one is $(1,-1/\theta)$.
Existence therefore does not ensure a representation-uniform factor.
For a fixed penalty, the classical factor approaches one as
$\theta\downarrow0$, while the essential factor is unchanged.
Classical ALM matches the essential factor if
$\beta_{\rm c}=\beta_{\rm e}/\varepsilon$, at the cost of a growing penalty.
\end{example}

\begin{example}[Tangency and escaping multipliers]\label{ex:disk}
Take
\begin{equation}\label{eq:disk}
 K=\{(u,r):u^2+(r-1)^2\le1\},\quad
 f(x)=\tfrac12(x-1)^2,\quad Ax=(x,0).
\end{equation}
The disk is tangent to $Y$ at the unique feasible point $x^*=0$.
Its normal cone there is vertical, whereas stationarity requires a
horizontal component equal to one. Thus no ambient multiplier exists.
From zero multipliers, unit-step Uzawa and unit-penalty ALM satisfy
\begin{equation}\label{eq:disk-rate}
 x_{\rm c}^k\sim(2/(3k))^{1/3},\qquad
 \norm{\lambda^k}\sim(3k/2)^{1/3}.
\end{equation}
The Uzawa law is \cite[Example 5.3]{BauschkeBorwein1994}, under an
isometric coordinate change; the disk also occurs in
\cite[Example 3.9]{Tan2026}. Here $g=(1,0)$ and
$Ax(\lambda)=g-P_Y\lambda$, so unit-step Uzawa gives
$\lambda^{k+1}=g+P_{Y^\perp}\lambda^k-P_K(g+P_{Y^\perp}\lambda^k)$.
In Dykstra's $Y,K$ cycle, let $y_n$ and $b_n$ be the successive
projections onto $Y$ and $K$, and let $p_n$ and $q_n$ be their correction
vectors. Starting at $b_0=g$ with $p_0=q_0=0$, the invariant
$b_n+p_n+q_n=g$ gives inductively
\begin{equation}\label{eq:dykstra-identity}
 q_n=\lambda^n,\quad p_n=-P_{Y^\perp}\lambda^{n-1},\quad
 y_n=Ax(\lambda^{n-1}).
\end{equation}

For unit-penalty ALM, write
$\lambda^k=(a_k,-t_k)$ and $r_k=\sqrt{a_k^2+t_k^2}$.
The dual optimality conditions give
$2a_{k+1}-a_k-1+a_{k+1}/r_{k+1}=0$ and
$\Delta t_k:= t_{k+1}-t_k=1-t_{k+1}/r_{k+1}$.
Absolute values reduce the proximal objective, and its boundary
stationarity gives $a_k>0,t_k\ge0$.
Theorem~\ref{thm:ambient} gives $a_k\to1$ and nonattainment gives
$t_k\to\infty$. Hence $\Delta t_k\sim1/(2t_k^2)$,
$t_k^3/k\to3/2$, and the geometric recurrence
$1-a_k=(1-a_{k-1})/2+a_k/(2r_k)$ yields $1-a_k\sim1/t_k$,
proving \eqref{eq:disk-rate}. Essential Uzawa reaches zero in one
unit step; essential ALM gives $x_{\rm e}^k=2^{-k}$.
\end{example}

\begin{example}[Contact order and algebraic convergence]\label{sec:contact}
For $K=\operatorname{epi}(c|u|^p)$, $c>0$, $p>1$,
retain $f,A$ from Example~\ref{ex:disk}.
Again $D=\{0\}$ and no ambient multiplier exists.
Theorem~\ref{thm:contact} specializes, with unit parameters, to
\begin{equation}\label{eq:scalar-rate}
 x_{\rm c}^k\sim
 \left(\frac{c^2p(2p-1)}{p-1}\right)^{-1/(2p-1)}
 k^{-1/(2p-1)} .
\end{equation}
Increasing contact order slows classical primal convergence without
changing $(f,A,D)$. Essential trajectories remain the same.
For each fixed admissible parameter, the exponent depends only on $p$;
the parameter changes the leading constant.
\end{example}

\subsection{Contact trajectories and fiber lifts}\label{sec:vector-theory}

Examples~\ref{cor:fixed} and~\ref{sec:contact} are instances of
the smooth contact model considered below.
For fixed admissible parameters, Theorem~\ref{thm:contact}
develops the trajectory asymptotics for multivariate contacts
and nonquadratic objectives, including the primal response
and the two dual-gap scales.
Proposition~\ref{prop:fiber} lifts these asymptotics to the
original variables through fiber reduction. The proofs are in Appendix~\ref{app:contact}.

\begin{theorem}[Local-contact asymptotics]\label{thm:contact}
Let $Ax=(x,0)$, $x\in\R^d$, and $K=\operatorname{epi}\varphi$.
Assume Assumptions~\ref{ass:base}--\ref{ass:smooth}, $f\in C^2$ near zero,
$a_*=-\nabla f(0)\ne0$ and $H=\nabla^2f(0)$. Let $\varphi\ge0$ be
$C^1$, strictly convex and superlinear, with
$\varphi(0)=0$, $\nabla\varphi(0)=0$. Let $p>1$ and let $\varphi_p$ be a strictly convex $C^1$ function,
positive away from zero and homogeneous of degree $p$ for positive
scalars. Suppose
\begin{equation}\label{eq:local}
 \varphi(v)=\varphi_p(v)+o(\norm v^p),\qquad
 \nabla\varphi(v)=\nabla\varphi_p(v)+o(\norm v^{p-1}),
\end{equation}
as $v\to0$ in $\R^d$. Define
\begin{equation}\label{eq:constants}
 \nabla\varphi_p(w)=a_*,\qquad
 \gamma_s=\frac{2p-1}{p-1}s\varphi_p(w).
\end{equation}
From zero multipliers, classical Uzawa with fixed $0<s\le\mu$, or
classical ALM with fixed $s>0$, has $\lambda^k=(a_k,-t_k)$ and
$x^k=\nabla f^*(-a_k)$ satisfying
\begin{align}
 t_k&\sim(\gamma_s k)^{(p-1)/(2p-1)},\label{eq:t-asym}\\
 x^k&=(\gamma_s k)^{-1/(2p-1)}(w+o(1)),\label{eq:x-asym}\\
 a_k-a_*&=-(\gamma_s k)^{-1/(2p-1)}(Hw+o(1)).\label{eq:a-asym}
\end{align}
The essential methods converge geometrically by Theorem~\ref{thm:benchmark}.

With $\ell_k=t_k^{-1/(p-1)}$, the gaps in \eqref{eq:gap-definitions} satisfy
\begin{equation}\label{eq:contact-gaps}
 \Phi(\lambda^k)=\tfrac12\ell_k^2w^\top Hw+o(\ell_k^2),\qquad
 \Sigma_K(\lambda^k)=(p-1)\varphi_p(w)\ell_k+o(\ell_k).
\end{equation}
Thus total-gap square-root recovery only gives $O(k^{-1/(4p-2)})$,
whereas the actual primal error is $\Theta(k^{-1/(2p-1)})$.

In particular, with fixed admissible parameters for both formulations,
\begin{equation}\label{eq:contact-primal-comparison}
 \norm{x_{\rm c}^k-x^*}=\Theta(k^{-1/(2p-1)}),\ \ 
 \norm{x_{\rm e}^k-x^*}=O(q^k),\ \ 
 \frac{\norm{x_{\rm e}^k-x^*}}{\norm{x_{\rm c}^k-x^*}}\longrightarrow0,
\end{equation}
where $q\in[0,1)$ is the corresponding essential factor in
\eqref{eq:linear}. The reachable component of the classical multiplier
has the same algebraic order as its primal response.

\end{theorem}

\begin{remark}
({\bf Relation to existing rates})
The escape exponent and leading constant in \eqref{eq:t-asym} follow
from \cite[Example 2.7]{BauschkeDaoNollPhan2016} after the reciprocal
change $z_k=1/t_k$. They coincide with the scalar proximal law for
$\psi(t)=ct^{-\alpha}$, where $\alpha=1/(p-1)$ and
$c=(p-1)\varphi_p(w)$; the associated value rates are covered by
\cite[Remark 2.3, Theorem 4.6 and Lemma A.1]{GRV}.
The model-specific steps verify $v_k/\ell_k\to w$ for the projection
coordinate and $x^k/\ell_k\to w$ for the coupled primal response.
Stationarity, Taylor expansion and Euler's identity then give the
reachable-force and gap formulas; Theorem~\ref{thm:benchmark} supplies
the essential comparison.
\end{remark}

We note that, for the classical methods, the slow algebraic convergence in Theorem~\ref{thm:contact} is not confined to the case where the primal variable coincides with the contact coordinate. The following proposition shows that this phenomenon occurs in more general cases.

\begin{proposition}[Surjective fiber lift]\label{prop:fiber}
Let $B:\R^n\to\R^d$ be surjective and $Ax=(Bx,0)$.
Assume Assumptions~\ref{ass:base}--\ref{ass:smooth} and the epigraph
assumptions of Theorem~\ref{thm:contact}. Define
$\xi(z)=\argmin_{Bx=z}f(x)$, $h(z)=f(\xi(z))$, and $x^*=\xi(0)$.
Assume $f\in C^2$ near $x^*$ and $a_*=-\nabla h(0)\ne0$. Put
\[
 H_f=\nabla^2f(x^*),\qquad
 H_h=(BH_f^{-1}B^\top)^{-1},\qquad
 R_B=H_f^{-1}B^\top H_h .
\]
Use \eqref{eq:constants} with this $a_*$ to define $w,\gamma_s$.
For zero-initialized classical Uzawa with fixed
$0<s\le\mu/\norm B^2$, or classical ALM with fixed $s>0$,
\[
 x^k-x^*=(\gamma_s k)^{-1/(2p-1)}(R_Bw+o(1)).
\]
The escaping component and reachable force obey
\eqref{eq:t-asym} and \eqref{eq:a-asym} with $H=H_h$, and
\eqref{eq:contact-gaps} holds with $H_h$.
The leading primal vector is nonzero because $BR_B=I$.
\end{proposition}

\begin{remark}
To relate the trajectory result to inverse-power dual-value estimates,
under the contact assumptions put
$\alpha=1/(p-1)$. A support maximizer at $(a_*,-t)$ has
$v=t^{-1/(p-1)}(w+o(1))$, so
$\Fc(a_*,-t)+p^*\sim(p-1)\varphi_p(w)t^{-\alpha}$.
In the zero-start comparator bound, balancing this tail with $t^2/(2W_k)$
gives a total-gap upper bound $O(W_k^{-\alpha/(\alpha+2)})$. This is the value exponent in \cite[Theorem 4.6]{GRV} with parameter
$-\alpha$, provided its slope inequality holds on the orbit.
\end{remark}

\section{Numerical experiments}\label{sec:numerics}
Numerical experiments test the preceding analysis in order: a controlled
contact family checks the exact rate, a graph model isolates a large
finite extension cost, and a coupled Gram model has no ambient multiplier. The last two models arise from real applications.
We denote by CU and EU the classical and essential Uzawa methods, 
respectively, and by CALM and EALM the classical and essential ALM methods, respectively.

The numerical tests were carried out on an Intel64
Family 6 Model 186 CPU. Every multiplier starts at zero.
Application models use ten seeds $0,\ldots,9$ per size. Each method is tuned on a separate validation seed at a small size, then its parameters are frozen. Uzawa tests safe-step factors
$0.25,0.5,1$; ALM tests penalties $1,10,100$. We select the fastest successful
candidate, or the least terminal error plus violation if none succeeds.
The application ALM runs approximate the exact updates: inner iterations
require normalized update residual at most $10^{-10}$ and a certified
dual-proximal error at most $10^{-6}/(k+1)^2$.
Independent small-instance checks use
CVXPY and Clarabel \cite{CVXPY,Clarabel}. For the real application models, each of the four methods was tuned separately, with ten test seeds per size. Times are reported as medians [25th, 75th percentiles] in seconds; in the case of a miss, the work at the cap is reported.

The raw primal error is given by
$$
e_k = \frac{\|x^k - x^*\|}{\max\{1, \|x^*\|\}},
$$
where $x^*$ is the exact solution of the problem if applicable.

\subsection{Artificial power contact}\label{sec:power-numerics}
\begin{figure}[htbp]\centering
\includegraphics[width=.95\linewidth]{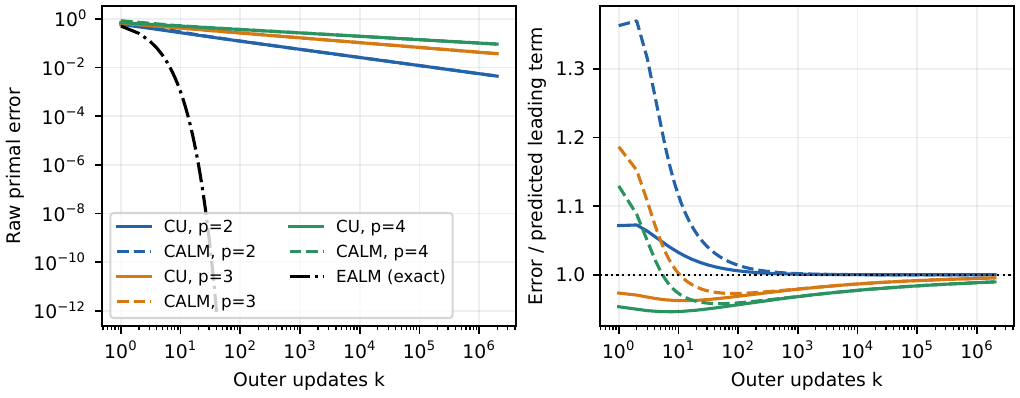}
\caption{Artificial contact: classical raw errors and their ratios to
the predicted leading terms. Solid/dashed curves are CU/CALM.
The black dash-dot curve is EALM.}
\label{fig:power-contact}
\end{figure}

Use $f(x)=(x-1)^2/2$, $Ax=(x,0)$ and
$K_p=\operatorname{epi}(|u|^p)$, $p=2,3,4$.
This is one parameterized family with fixed primal solution $x^*=0$,
$D=\{0\}$ and no classical multiplier.
CU/CALM use $\tau=\beta=1$ for two million updates. 
Example~\ref{sec:contact} predicts
$|x^k|\sim C_pk^{-1/(2p-1)}$ with
$C_p=[p(2p-1)/(p-1)]^{-1/(2p-1)}$.
By contrast, EU gives zero after one update and EALM gives $2^{-k}$.
Table~\ref{tab:power-contact} gives the numerical results which test the exponent and leading constant, where
$R_k=|x^k|/(C_pk^{-1/(2p-1)})$.
The observed slopes approach $-1/3,-1/5,-1/7$, which agrees well with the theoretical findings.
We also observe that, for higher $p$, finite-step deviations from the leading term are larger  (see Figure~\ref{fig:power-contact}).
\begin{table}[htbp]\centering\small
\caption{Contact exponent and leading constant }%at two million updates; slopes use the final half of the run.
\label{tab:power-contact}
\begin{tabular}{@{}rrrrrr@{}}\toprule
$p$ & predicted & CU slope & CALM slope & CU $R_k$ & CALM $R_k$\\\midrule
2 & -0.33333 & -0.33333 & -0.33334 & 1.00000 & 1.00000\\
3 & -0.20000 & -0.19900 & -0.19900 & 0.99539 & 0.99539\\
4 & -0.14286 & -0.14125 & -0.14125 & 0.98963 & 0.98963\\
\bottomrule\end{tabular}\end{table}

\subsection{Graph elastic nets: large finite extension cost}\label{sec:graph}
Let $A\in\R^{n\times m}$ be the incidence matrix of two Hamiltonian
cycles, one naturally ordered and one seeded and permuted, after
removing duplicate edges. For $n=256,1024,2048$, $m\approx2n$,
$d_{\max}\le4$ and $Y=\mathbf1^\perp$. Minimize the elastic net
\cite{ZouHastie}
\begin{equation}\label{eq:elastic}
 f(x)=\tfrac12\sum_jh_j(x_j-g_j)^2+0.02\norm x_1,\qquad h_j\sim\mathcal U[1,2],
\end{equation}
subject to $Ax\in K_r$, where
\begin{equation}\label{eq:balls}
 K_r=\overline B(b_Y+b_\perp,\rho/r),\quad
 b_\perp=\rho\sqrt{r^{-2}-1}\,\mathbf1/\sqrt n,\quad r=1,\ 0.1,\ 0.01 .
\end{equation}
All representations have $D=\overline B_Y(b_Y,\rho)$, with
\begin{equation}\label{eq:graph-projection}
 P_Dz=b_Y+\min\{1,\rho/\norm{P_Yz-b_Y}\}(P_Yz-b_Y).
\end{equation}
The factor is one at a zero denominator.
A normal $\nu=c(y-b_Y)$ extends to
$\lambda=c(y-b_Y-b_\perp)$, so $\norm\lambda/\norm\nu=1/r$.
Multipliers exist, but their extension becomes poorly conditioned.

For each seed, generate a 30\% sparse Gaussian $x^*$ and centered
Gaussian $\nu^*$ with entry scale $0.2/\sqrt n$. Set
$\rho=0.05\max(1,\norm{Ax^*})$,
$b_Y=Ax^*-\rho\nu^*/\norm{\nu^*}$ and
$g_j=x_j^*+[(A^\top\nu^*)_j+q_j]/h_j$,
where $q_j=0.02\operatorname{sign}(x_j^*)$ on its support and
$q_j\sim\mathcal U[-0.02,\ 0.02]$ elsewhere.
These choices certify the same optimizer for all $r$.
The updates evaluate the exact soft-threshold response; $x^*$ is used
for the error diagnostic.
The safe Uzawa step is $0.95\min h_j/(2d_{\max})$ times its tuned factor {\color{blue}$s$}.
Stop at relative raw error $\le10^{-5}$ and normalized reachable-ball
violation $\le10^{-6}$, checked every ten Uzawa updates or each ALM update.

\begin{figure}[htbp]\centering
\includegraphics[width=.95\linewidth]{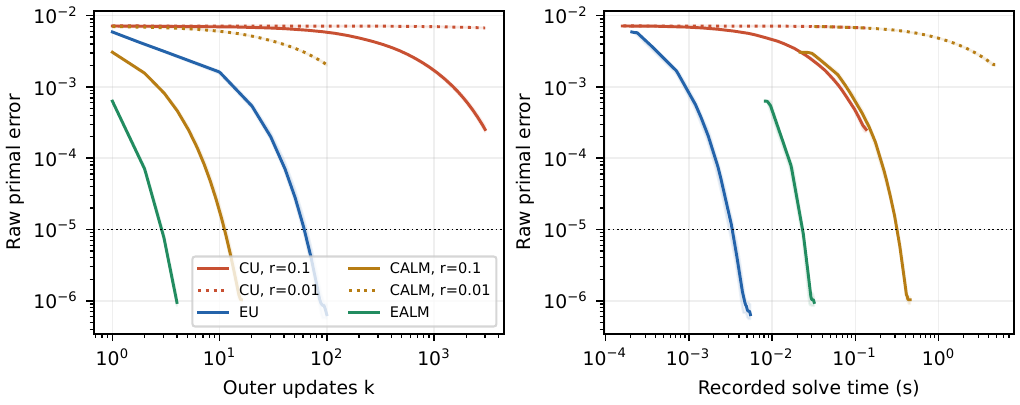}
\caption{Graph model with $n=1024$} 
\label{fig:graph-four}
\end{figure}

Numerical results for $n=1024$ are reported in Table~\ref{tab:graph-scaling} and Figure~\ref{fig:graph-four}. For other cases, we observed similar results. Essential methods use the same $D$ for
every $r$. At $r=0.1$, tuned CALM takes a median $0.419$ seconds
and 15.5 updates, versus $0.0291$ seconds and four updates for EALM;
at $r=0.01$ both classical methods exhaust their budgets.
Shallow ambient representations slow the classical methods,
whereas benign $r=1$ gives no systematic essential time advantage.
Parameter tuning substantially improves classical ALM. These results
show how removing the ambient extension cost changes convergence.
\begin{table}[htbp]\centering\scriptsize
\setlength{\tabcolsep}{3pt}
\caption{Numerical results for graph elastic nets}%: four core methods separately tuned, ten test seeds per size. Time is median [25th,75th percentile] in seconds; a miss reports work at the cap.
\label{tab:graph-scaling}
\begin{tabular}{@{}rllrrrrrr@{}}
\toprule
size & method & $r$ & $s$ & hits & updates & error & total s [IQR] & inner\\\midrule
1024 & CU & 0.01 & 1 & 0/10 & 3000 & $6.71\!\times\!10^{-3}$ & 0.128 [0.125,0.13] & 0\\
1024 & CALM & 0.01 & 100 & 0/10 & 100 & $2.06\!\times\!10^{-3}$ & 4.49 [4.47,4.52] & 57525\\
1024 & CU & 0.1 & 1 & 0/10 & 3000 & $2.53\!\times\!10^{-4}$ & 0.129 [0.126,0.13] & 0\\
1024 & CALM & 0.1 & 100 & 10/10 & 15.5 & $1.03\!\times\!10^{-6}$ & 0.419 [0.408,0.428] & 5417.5\\
1024 & EU & all & 1 & 10/10 & 90 & $6.39\!\times\!10^{-7}$ & 0.00469 [0.00454,0.00499] & 0\\
1024 & EALM & all & 10 & 10/10 & 4 & $9.49\!\times\!10^{-7}$ & 0.0291 [0.0281,0.03] & 320\\
\bottomrule\end{tabular}
\end{table}

\subsection{Coupled Gram calibration: absent ambient multipliers}\label{sec:snl}
Semidefinite sensor network localization (SNL) models motivate the
following simulated calibration problem \cite{BiswasEtAl}.
For $q=16,64,256$, minimize
\begin{equation}\label{eq:temporal-gram}
 f(X)=\tfrac12\sum_{j=1}^q\norm{X_j-G_j}_F^2+
 \tfrac{0.3}{2}\sum_{j=1}^{q-1}\norm{X_{j+1}-X_j}_F^2
\end{equation}
over $X_j\in\mathbb S^5$ with the $(1,1)$-element $(X_j)_{11}=0$ and $X_j\succeq0$.
The map $A$ embeds $14q$ Frobenius-isometric free coordinates, and
$K=(\mathbb S_+^5)^q$ where $\mathbb S_+^5 = \{X\in \mathbb S^5:\ X\succeq0 \}$ is the set of all symmetric positive semi-definite(PSD) matrices. In $D$, PSD feasibility forces calibration rows
and columns to vanish, leaving freely varying $4\times4$ PSD blocks.
Thus $D$ is non-singleton and nonpolyhedral.
$P_K$ clips full eigenvalues; $P_D$ zeroes calibration rows and clips
the remaining blocks. Both cost $O(q)$ at fixed block size.
The Hessian $\mathcal H$ of $f$ in free coordinates satisfies $I\preceq\mathcal H\preceq2.2I$. In the proposed methods, we need to solve tridiagonal systems to get the primal variables. 

Generate four moving two-dimensional sensor vectors with Gaussian
displacements of scale $0.02$ and one stipulated zero calibration channel.
Add symmetric Gaussian noise of scale $0.15$ to their Gram observations
and reset the calibration diagonal to zero. 
At $X_j^*=\operatorname{diag}(0,Z_j^*)$, an ambient PSD normal
is negative semidefinite and annihilates $X_j^*$. Stationarity requires
its cross row to equal the observed cross row, and hence necessarily
\begin{equation}\label{eq:gram-obstruction}
 ((G_j)_{1i})_{i=2}^5\perp\Range Z_j^*\quad\hbox{for every }j.
\end{equation}
The block optimizer is independent of the cross-row noise. Conditional on
a nonzero block, continuous cross noise violates this condition almost
surely. This results in that an ambient classical multiplier does not exist.

Let $v^k$ denote the classical or essential multiplier and
$x^k=x(v^k)$ its raw response. In free coordinates, set
$z_k=P_Dx^k$ and $\nu_k=P_{D^\circ}(P_Yv^k)$, where
$D^\circ=\{\nu\in Y:\ip{\nu}{z}\le0\text{ for every }z\in D\}$.
Strong convexity and feasible primal--dual comparison give
\begin{equation}\label{eq:gram-certificate}
 \begin{aligned}
 G_k^{\rm gap}&=\tfrac12\norm{z_k-x(\nu_k)}_{\mathcal H}^2-\ip{\nu_k}{z_k},\\
 \delta_k&=\frac{\norm{x^k-z_k}}{\max(1,\norm{z_k})},\qquad
 \frac{\norm{x^k-x^*}}{\max(1,\norm{z_k})}
 \le E_k:=\frac{\sqrt{2G_k^{\rm gap}}}{\max(1,\norm{z_k})}+\delta_k .
 \end{aligned}
\end{equation}
The stop criterion of the algorithms is the raw primal error bound $E_k\le10^{-5}$ and $\delta_k\le10^{-6}$, checked every five
Uzawa updates or each ALM update; $\tau$ is selected from $0.25,0.5,1$.

\begin{figure}[H]\centering
\includegraphics[width=.95\linewidth]{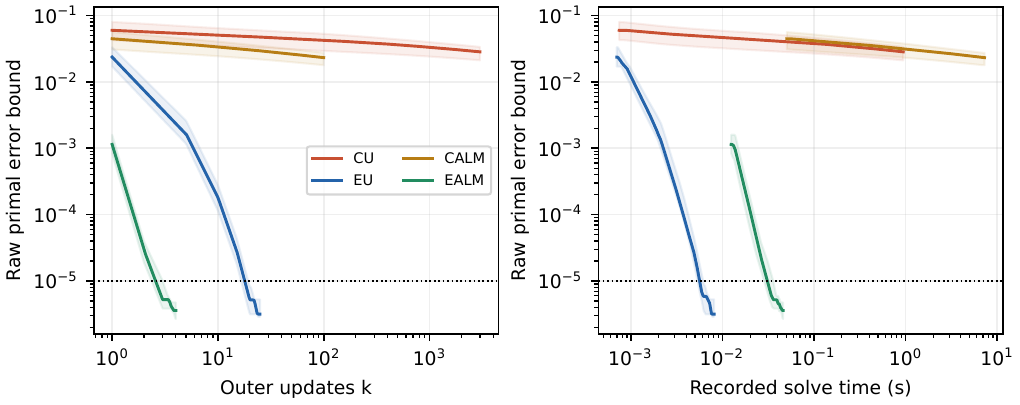}
\caption{Coupled Gram model with $q=64$}
\label{fig:gram-four}
\end{figure}

For all the tested cases, we have similar results. We only report the numerical results of the case where $q=64$ in Table~\ref{tab:gram-scaling} and Figure~\ref{fig:gram-four} here. 
Both essential methods meet the target on all 30 test instances;
both classical methods exhaust their budgets. Classical
ALM still has $E_k=0.0233$ after 100 updates, whereas EALM reaches
$3.59\times10^{-6}$ in three updates. Essential iterations solve the attained reduced dual of this
degenerate model. The contact theorem concerns a single epigraph contact,
so these PSD experiments test the general convergence framework.
The time comparison includes projection and inner work as well as
outer updates.
\begin{table}[htbp]\centering\scriptsize
\setlength{\tabcolsep}{3pt}
\caption{Numerical results for Temporal Gram calibration}%: four core methods separately tuned, ten test seeds per size. Time is median [25th,75th percentile] in seconds; a miss reports work at the cap.
\label{tab:gram-scaling}
\begin{tabular}{@{}rlrrrrrr@{}}
\toprule
size & method & $s$ & hits & updates & error & total s [IQR] & inner\\\midrule
64 & EU & 1 & 10/10 & 20 & $3.17\!\times\!10^{-6}$ & 0.00661 [0.00648,0.00727] & 0\\
64 & EALM & 100 & 10/10 & 3 & $3.59\!\times\!10^{-6}$ & 0.0361 [0.0354,0.0425] & 120\\
64 & CU & 1 & 0/10 & 3000 & $0.0284$ & 0.935 [0.93,0.941] & 0\\
64 & CALM & 100 & 0/10 & 100 & $0.0233$ & 7.05 [7.01,7.1] & 21400\\
\bottomrule\end{tabular}
\end{table}

\section{Conclusion}
Essential multipliers separate reachable stationarity from ambient
normal extension. This yields Uzawa and ALM on an attained reduced dual
and a common proof route for classical primal convergence without
ambient multiplier existence. The key distinction is between primal
recovery and its speed: a poor representation can leave the former
intact while imposing a large extension cost or a slowly escaping
multiplier trajectory. The finite-budget barrier quantifies delayed
progress, while the contact analysis reduces the coupled orbit to an
established scalar power-law mechanism and identifies its primal
response. The escape exponent and its scalar leading constant are
inherited, not separate innovations.
The three numerical studies compare the resulting
trajectories and recorded work, including projection and inner solves.
Under smoothness, primal and reachable-dual errors have
equivalent rates, whereas the total ambient dual gap can decay on a
different scale. This distinction connects the essential geometric
benchmark to the slower classical contact trajectories.

\section*{Acknowledgements}
The work of using GPT for literature retrieval, paper polishing, and code checking.
The authors are solely responsible for the final content, analysis, and
conclusions.

\appendix
\section{Proof and fiber reduction for local contact}\label{app:contact}

\begin{proof}[Proof of Theorem~\ref{thm:contact}]
Put $u(a)=\nabla f^*(-a)$ and $b=(2p-1)/(p-1)$.
The vertical normal at $(0,0)$ cannot extend $a_*\ne0$.
Theorem~\ref{thm:ambient} and Proposition~\ref{prop:primal-dual} give
$u(a_k)\to0$, $a_k\to a_*$ and $\norm{\lambda^k}\to\infty$.
The epigraph projection lies on its boundary and yields
\begin{align}
 t_{k+1}&=t_k+s\varphi(v_{k+1}),\label{eq:t-rec}\\
 a_{k+1}&=t_{k+1}\nabla\varphi(v_{k+1}),\label{eq:normal-rec}\\
 a_{k+1}&=a_k+s(u(a_k)-v_{k+1})&&\text{(Uzawa)},\label{eq:u-rec}\\
 a_{k+1}&=a_k+s(u(a_{k+1})-v_{k+1})&&\text{(ALM)}.\label{eq:a-rec}
\end{align}
Thus $t_k\uparrow\infty$. Since $\nabla\varphi(v_k)=a_k/t_k\to0$
and $\norm{\nabla\varphi(v)}\ge\varphi(v)/\norm v$,
superlinearity bounds $v_k$; strict convexity then gives $v_k\to0$.
For $\ell_k=t_k^{-1/(p-1)}$, Euler's identity, positivity on the unit
sphere and \eqref{eq:local} give
$\norm{\nabla\varphi(v)}\asymp\norm v^{p-1}$ near zero.
Consequently $v_k/\ell_k$ lies in a compact annulus and satisfies
$\nabla\varphi_p(v_k/\ell_k)=a_*+o(1)$.
Coercivity and strict convexity of $\varphi_p-\ip{a_*}{\cdot}$
identify its unique minimizer $w\ne0$, so
\begin{equation}\label{eq:v-asym}
 v_k=\ell_k(w+o(1)),\qquad
 \varphi(v_k)=\ell_k^p(\varphi_p(w)+o(1)).
\end{equation}

Equation~\eqref{eq:t-rec} becomes
$t_{k+1}-t_k=(s\varphi_p(w)+o(1))t_{k+1}^{-(b-1)}$,
which implies $t_{k+1}/t_k\to1$. Setting $z_k=1/t_k$ gives
\[
 z_k=z_{k+1}+\delta_k z_{k+1}^{b+1},\qquad
 \delta_k=(t_{k+1}-t_k)t_{k+1}^{b-1}\frac{t_{k+1}}{t_k}
 \longrightarrow s\varphi_p(w)>0.
\]
As $z_k/z_{k+1}\to1$, \cite[Example 2.7]{BauschkeDaoNollPhan2016}
applies with exponent $b+1$ and yields
$z_k k^{1/b}\to(bs\varphi_p(w))^{-1/b}$.
This proves \eqref{eq:t-asym} and
$\ell_k\sim(\gamma_s k)^{-1/(2p-1)}$.

For $e_k=a_k-a_*$, the contraction estimates used in
Theorem~\ref{thm:benchmark}, applied to $f^*(-\cdot)$,
give $\norm{e_{k+1}}\le q\norm{e_k}+C\norm{v_{k+1}}$ with $q<1$.
Because $\ell_k/\ell_{k+1}\to1$, the scaled errors
$E_k=e_k/\ell_k$ satisfy $\norm{E_{k+1}}\le q'\norm{E_k}+C'$
eventually for some $q'<1$; hence they are bounded.
The inverse function theorem now gives
$u(a_k)=-H^{-1}e_k+o(\ell_k)$.
Rescaling \eqref{eq:u-rec} and \eqref{eq:a-rec} yields, respectively,
\[
 E_{k+1}=(I-sH^{-1})E_k-sw+o(1),\qquad
 (I+sH^{-1})E_{k+1}=E_k-sw+o(1),
\]
whose limiting maps are strict contractions with common fixed point
$-Hw$. The bounded sequence $Z_k=E_k+Hw$ therefore satisfies
$Z_{k+1}=QZ_k+o(1)$, $\norm Q<1$; taking the limsup of its norm
gives $Z_k\to0$. Thus $E_k\to-Hw$ and $u(a_k)/\ell_k\to w$,
proving \eqref{eq:x-asym}--\eqref{eq:a-asym}.

Finally, Taylor expansion gives
$\Phi(\lambda^k)=\tfrac12 e_k^\top H^{-1}e_k+o(\norm{e_k}^2)$.
Normality makes $v_k$ the support maximizer, so
$\Sigma_K(\lambda^k)=\ip{a_k}{v_k}-t_k\varphi(v_k)$.
Substitute \eqref{eq:v-asym}, $e_k=-\ell_k(Hw+o(1))$ and
Euler's identity $\ip{a_*}{w}=p\varphi_p(w)$ to obtain
\eqref{eq:contact-gaps}. Equation~\eqref{eq:recovery} gives the weaker
total-gap bound; \eqref{eq:essential-primal-product}, $w\ne0$ and
Proposition~\ref{prop:primal-dual} give the remaining comparisons.
\end{proof}

\begin{proof}[Proof of Proposition~\ref{prop:fiber}]
Partial minimization gives $h^*(a)=f^*(B^\top a)$; conjugacy
\cite{BC2017} makes $h$ $\mu/\norm B^2$-strongly convex and
$M/(\sigma_B^+)^2$-smooth.
Since $H_f\succ0$ and $B$ is surjective, the fiber KKT matrix
$\left(\begin{smallmatrix}H_f&B^\top\\B&0\end{smallmatrix}\right)$
is invertible. The implicit function theorem gives
$h\in C^2$ near zero, $\nabla^2h(0)=H_h$ and
$\xi(z)=x^*+R_Bz+o(\norm z)$.
Minimizing over fibers identifies both dual updates exactly with those
for $h$ in Theorem~\ref{thm:contact}, with the stated step restrictions.
Apply that theorem and lift through $\xi$.
The conjugacy identity also preserves both gap expressions, and
$BR_B=I$ ensures $R_Bw\ne0$.
\end{proof}

\end{document}